\documentclass[11pt,a4paper,reqno]{amsart}

\usepackage[T1]{fontenc}
\usepackage[utf8]{inputenc}
\usepackage{lmodern}
\usepackage{amssymb,mathtools}
\usepackage[a4paper,left=2.8cm,right=2.8cm,top=2.9cm,bottom=2.9cm]{geometry}
\usepackage{enumitem}
\usepackage{microtype}
\usepackage{xcolor}
\usepackage[colorlinks=true,linkcolor=blue!45!black,citecolor=blue!100!black,
            urlcolor=blue!45!black]{hyperref}
\hypersetup{
  pdftitle={The full isometry group of a sub-Riemannian manifold},
  pdfauthor={Zaili Yan, Hui Zhang, Shaoxiang Zhang},
  pdfkeywords={sub-Riemannian manifold, isometry group, distance coordinates,
               smooth point, Lie transformation group}}

\numberwithin{equation}{section}
\theoremstyle{plain}
\newtheorem{theorem}{Theorem}[section]
\newtheorem{lemma}[theorem]{Lemma}
\newtheorem{proposition}[theorem]{Proposition}
\newtheorem{corollary}[theorem]{Corollary}
\theoremstyle{definition}
\newtheorem{example}[theorem]{Example}
\newtheorem{remark}[theorem]{Remark}

\newcommand{\R}{\mathbb{R}}
\newcommand{\D}{\mathcal{D}}
\newcommand{\cA}{\mathcal{A}}
\newcommand{\cC}{\mathcal{C}}
\newcommand{\dd}{\mathrm{d}}
\newcommand{\Exp}{\operatorname{Exp}}
\newcommand{\Isom}{\operatorname{Isom}}
\newcommand{\id}{\mathrm{id}}
\newcommand{\Bbar}{\overline{B}}
\newcommand{\up}{^{\uparrow}}
\newcommand{\norm}[1]{\lVert #1\rVert}
\newcommand{\abs}[1]{\lvert #1\rvert}
\newcommand{\pair}[2]{\langle #1,#2\rangle}

\title[The full isometry group of a sub-Riemannian manifold]
      {The full isometry group of a sub-Riemannian manifold}

\author{Zaili Yan}
\address{School of Mathematics and Statistics, Ningbo University,
Ningbo, Zhejiang 315211, People's Republic of China}
\email{yanzaili@nbu.edu.cn}

\author{Hui Zhang}
\address{School of Mathematics, Southeast University,
Nanjing 211189, People's Republic of China}
\email{huizhang@mail.nankai.edu.cn}

\author{Shaoxiang Zhang}
\address{College of Mathematics and Systems Science,
Shandong University of Science and Technology, Qingdao 266590,
People's Republic of China}
\email{zhangsx@sdust.edu.cn}


\begin{document}

\begin{abstract}
Let $d$ be the Carnot--Carath\'eodory distance of a connected sub-Riemannian
manifold $M$. We prove that every distance-preserving bijection of $(M,d)$ is a
$C^\infty$ diffeomorphism, and that the group $\Isom(M,d)$ of all these maps,
with the compact-open topology, is a Lie transformation group of $M$ with compact
isotropy subgroups. For equiregular manifolds this is a theorem of Capogna and
Le~Donne. In our result the growth vector, and even the rank of the horizontal
distribution, may change from point to point, and $d$ need not be complete. The proof rests on Agrachev's theorem on the smooth points of $d$,
which allows us to find, near every point $p$ of $M$, singular or not, smooth coordinates
of the form
$x\mapsto\bigl(\tfrac12d(q_1,x)^2,\dots,\tfrac12d(q_n,x)^2\bigr)$ which an
isometry carries to coordinates of the same form.
\end{abstract}

\maketitle

\section{Introduction}\label{sec:intro}

Let $(M,h)$ be a connected Riemannian manifold and let $d$ be its distance. Myers
and Steenrod~\cite{MyS} proved in 1939 that every bijection $g\colon M\to M$ with
\begin{equation}\label{eq:iso}
  d(gx,gy)=d(x,y)\qquad\text{for all }x,y\in M
\end{equation}
is a $C^\infty$ diffeomorphism satisfying $g^*h=h$, and that these maps form a Lie
transformation group of $M$. Other proofs are due to Palais~\cite{Pa1} and
Kobayashi~\cite[Chapter~II]{Ko}, and metrics of low regularity were treated by
Calabi and Hartman~\cite{CaH} and by Taylor~\cite{Ta}. In Finsler geometry the
smoothness of isometries was proved by Brickell~\cite{Br} in dimension at least
three. Deng and Hou~\cite[Theorems~2.2 and~3.3]{DH} then obtained the full analogue
of the Myers--Steenrod theorem in all dimensions, for metrics which need not be
reversible; see \cite{AK,MT} for other approaches and refinements.

The purpose of this paper is to prove the Myers--Steenrod theorem for arbitrary
sub-Riemannian manifolds. These spaces appear in control theory, in the study of
hypoelliptic operators and as limits of Riemannian manifolds; general references
are \cite{ABB,Be,Mo2}. We first fix the definitions.

\subsection{Sub-Riemannian manifolds}\label{ss:def}
Let $M$ be a connected smooth manifold of dimension $n\ge1$. Manifolds are always
Hausdorff, second countable and without boundary. As in \cite[Chapter~3]{ABB}, a
\emph{sub-Riemannian structure} on $M$ is a pair $(U,f)$, where $U\to M$ is a
Euclidean vector bundle and $f\colon U\to TM$ is a smooth morphism of vector bundles
over the identity of $M$, such that the family
$\D=\{f\circ\sigma:\sigma\in\Gamma(U)\}$ of horizontal vector fields is bracket
generating. That is, if we put
\begin{equation}\label{eq:flag}
  \D^1=\D,\qquad \D^{j+1}=\D^j+[\D,\D^j],\qquad
  \D^j_q=\{X(q):X\in\D^j\}\subset T_qM ,
\end{equation}
then for every $q\in M$ we have $\D^s_q=T_qM$ for some integer $s=s(q)$. The
\emph{horizontal space} $\D_q=\D^1_q=f(U_q)$ carries the norm
\begin{equation}\label{eq:norm}
  \norm v=\min\{\abs u:u\in U_q,\ f(u)=v\},\qquad v\in\D_q .
\end{equation}
A Lipschitz curve $\gamma\colon[0,1]\to M$ is called \emph{horizontal} if
$\dot\gamma(t)=f(u(t))$ for almost every $t$, where the control
$u(t)\in U_{\gamma(t)}$ is measurable and essentially bounded. The
\emph{Carnot--Carath\'eodory distance} of $x,y\in M$ is
\begin{equation}\label{eq:cc}
  d(x,y)=\inf\Bigl\{\ell(\gamma)=\int_0^1\norm{\dot\gamma(t)}\,\dd t\;:\;
  \gamma\text{ horizontal},\ \gamma(0)=x,\ \gamma(1)=y\Bigr\}.
\end{equation}
By the Rashevskii--Chow theorem \cite[Theorem~3.31]{ABB}, $d$ is finite and induces
the topology of $M$. We call $(M,U,f)$, or simply $M$, a \emph{sub-Riemannian
manifold}. If $U=TM$ and $f=\id$, we recover Riemannian manifolds. If $f$ is
injective, we obtain a bracket-generating distribution $\D\subset TM$ of constant
rank together with a smooth inner product on it.

A point $q\in M$ is \emph{regular} if each of the functions
$x\mapsto\dim\D^j_x$, $j\ge1$, is constant near $q$, and \emph{singular} otherwise.
These functions are integer valued and lower semicontinuous, and near a given point only
finitely many of them are not constant. Hence the regular points form an open dense subset
of $M$. The structure is \emph{equiregular} if there are no singular points. The two
standard examples with singular points are the Grushin plane
\begin{equation}\label{eq:grushin}
  M=\R^2,\qquad X_1=\partial_x,\qquad X_2=x\,\partial_y,
\end{equation}
and the flat Martinet structure
\begin{equation}\label{eq:martinet}
  M=\R^3,\qquad X_1=\partial_x+\tfrac12y^2\,\partial_z,\qquad X_2=\partial_y,
\end{equation}
where in both cases $U=M\times\R^2$ and $f(u)=u_1X_1+u_2X_2$. In \eqref{eq:grushin}
the rank $\dim\D_q$ drops from $2$ to $1$ on the line $\{x=0\}$. In
\eqref{eq:martinet} the rank is always $2$, but $[X_1,X_2]=-y\,\partial_z$, and hence
$\dim\D^2_q$ drops from $3$ to $2$ on the plane $\{y=0\}$.

By an \emph{isometry} of $(M,d)$ we mean a bijection $g\colon M\to M$ satisfying
\eqref{eq:iso}; no regularity is assumed. The group of all isometries is denoted by
$\Isom(M,d)$ and is given the compact-open topology.

\subsection{Earlier results}\label{ss:known}
The systematic study of isometries of sub-Riemannian manifolds began with
Strichartz~\cite{St1,St2} and Hamenst\"adt~\cite{Ha}. Hamenst\"adt stated that isometries
are smooth for every bracket-generating distribution of constant rank
\cite[Theorem~6.2]{Ha}. Her proof relies on the assertion of \cite{St1} that all
minimizers are normal geodesics, that is, projections of solutions of Hamilton's equations
(see Section~\ref{ss:ham} below). This assertion is not correct in general. In \cite{St2}
it was restricted to strongly bracket-generating distributions, and
Montgomery~\cite{Mo1} constructed minimizers on a distribution of Martinet type which are
not normal; see also \cite{LS}. Thus \cite{Ha} gives the smoothness of isometries when all
minimizers are normal, as is pointed out in \cite{CL}.

An isometry of a Carnot group is the composition of a left translation and a group
automorphism \cite{Ha,Ki,LO}, and Le~Donne and Ottazzi~\cite{LO} showed that isometries of
sub-Finsler homogeneous manifolds are analytic. The Lie group of smooth isometries of a
complemented sub-Riemannian manifold was studied by Hladky~\cite{Hl}.

The equiregular case was settled by Capogna and Le~Donne~\cite{CL}. They
prove that an isometry $g$ is smooth if there are smooth volume forms $\mu,\mu'$ on
$M$ with
\begin{equation}\label{eq:volume}
  g_*\mu=\mu',
\end{equation}
because the functions $x_i\circ g$, where the $x_i$ are local coordinates, then solve
subelliptic equations with smooth coefficients \cite[Theorem~1.3]{CL}. On an
equiregular manifold, \eqref{eq:volume} holds if $\mu=\mu'$ is Popp's volume
\cite[Theorem~1.4]{CL}. It follows that isometries of equiregular manifolds are
smooth and that $\Isom(M,d)$ is a Lie group
\cite[Corollary~1.5 and Theorem~1.6]{CL}. When there are singular points, the
argument still gives the smoothness of $g$ on the open dense set of regular points
\cite[Theorem~1.2]{CL}, but no information is obtained at the singular ones. Indeed,
Popp's volume is only defined on the regular part of $M$. By the formula in
\cite{BR1}, for \eqref{eq:grushin} and \eqref{eq:martinet} it is a constant multiple of
\begin{equation}\label{eq:popp}
  \abs x^{-1}\,\dd x\,\dd y\qquad\text{and}\qquad \abs y^{-1}\,\dd x\,\dd y\,\dd z,
\end{equation}
respectively, and neither density extends smoothly to the singular set.

As far as we know, the behaviour of isometries near singular points has only been
studied for special classes of structures. Grochowski and Warhurst~\cite{GW} studied the
group of smooth isometries of complete sub-Riemannian metrics on Martinet type
distributions. Almost-Riemannian
structures are Riemannian on an open dense set and degenerate on a singular locus, as in
\eqref{eq:grushin}; isometries of such structures on Lie groups were investigated in
\cite{JZA,ADG}. The authors of \cite{ADG} point
out that the smoothness of an isometry across the singular locus cannot be taken for
granted, and that this makes their problem considerably harder.

\subsection{The main result}\label{ss:main}
Let $I(M)$ be the group of those diffeomorphisms $\varphi$ of $M$ for which there is a
diffeomorphism $\varphi_U$ of $U$ covering $\varphi$ with
\begin{equation}\label{eq:Uiso}
  \dd\varphi\circ f=f\circ\varphi_U,\qquad
  \abs{\varphi_U(u)}=\abs u\quad(u\in U).
\end{equation}
Smooth isometries of this kind are the basic tool in the study of homogeneous and geodesic
orbit sub-Riemannian manifolds; see \cite{YAD2,AYZZ}. Every $\varphi\in I(M)$ maps
horizontal curves to horizontal curves of the same length, and hence
$I(M)\subset\Isom(M,d)$. An, Deng and the first author proved in
\cite[Theorem~8.3]{YAD1} that $I(M)$ is a Lie transformation group of $M$ with compact
isotropy subgroups, even if the fibres of $U$ carry Minkowski norms instead of Euclidean
ones. For the full group $\Isom(M,d)$ the question was left open in
\cite[Section~8]{YAD1}, even in the sub-Riemannian setting. Our main result answers it for
all sub-Riemannian manifolds.

\begin{theorem}\label{thm:main}
Let $(M,U,f)$ be a connected sub-Riemannian manifold with Carnot--Carath\'eodory
distance $d$. Then every isometry of $(M,d)$ is a $C^\infty$ diffeomorphism of $M$.
With the compact-open topology, $G=\Isom(M,d)$ is a Lie group, the action
\[
  G\times M\longrightarrow M,\qquad (g,x)\longmapsto gx,
\]
is $C^\infty$, and the isotropy subgroup $G_p=\{g\in G:gp=p\}$ is compact for every
$p\in M$.
\end{theorem}

We make no assumption on the flag \eqref{eq:flag}, on the function $q\mapsto\dim\D_q$,
or on the completeness of $d$. As in the Riemannian case, the isometries turn out to
be exactly the diffeomorphisms which preserve $\D$ and $\norm{\cdot}$, and if $f$ is
injective, then $\Isom(M,d)=I(M)$; see Proposition~\ref{prop:structure} and
Remark~\ref{rem:Uiso}. We do not consider the sub-Finslerian case here.

The main point is the smoothness of a single isometry $g$. A priori, very little is known
about $g$. In local coordinates near a point $p$ we have
\begin{equation}\label{eq:holder}
  C^{-1}\abs{x-y}\le d(x,y)\le C\abs{x-y}^{1/s},\qquad s=s(p),
\end{equation}
where $s(p)$ is as in \eqref{eq:flag} and $C>0$ is a constant. The first inequality is
elementary, and the second one is \cite[Proposition~11.1]{ABB}. The exponent cannot be
improved in general; for example, $d(0,(0,y))=(2\pi\abs y)^{1/2}$ on the Grushin plane.
Thus \eqref{eq:iso} only shows that $\abs{gx-gy}\le C'\abs{x-y}^{1/s}$ near $p$, whereas in
the Riemannian case $s=1$ and $g$ is Lipschitz.

Once we know that isometries are smooth, the other statements follow from the classical
theorems of van~Dantzig and van~der Waerden and of Bochner and Montgomery. Without some
regularity of the isometries one cannot argue in this way. Indeed, if a compact group
$K$ acts continuously and effectively on a connected manifold $N$ and $\rho$ is a
distance inducing the topology of $N$, then
\[
  \rho_K(x,y)=\max_{k\in K}\rho(kx,ky)
\]
is a $K$-invariant distance inducing the same topology. For this reason, the statement
that $\Isom(N,\rho)$ is a Lie group for all $N$ and all such $\rho$ is equivalent to the
Hilbert--Smith conjecture; see~\cite{Par} for the latter.

\subsection{Idea of the proof}\label{ss:idea}
Our proof uses neither an invariant volume nor subelliptic estimates. For $q\in M$ we
consider the function
\begin{equation}\label{eq:S}
  S_q\colon M\to\R,\qquad S_q(x)=\tfrac12\,d(q,x)^2 .
\end{equation}
If $g$ is an isometry, then $S_{gq}\circ g=S_q$. Let $p\in M$, and suppose that we can
find $q_1,\dots,q_n\in M$ such that $\Psi=(S_{q_1},\dots,S_{q_n})$ is a smooth coordinate
system near $p$ and $\Psi'=(S_{gq_1},\dots,S_{gq_n})$ is a smooth coordinate system
near $gp$. Then
\begin{equation}\label{eq:idea}
  g=(\Psi')^{-1}\circ\Psi\qquad\text{near }p,
\end{equation}
and $g$ is smooth near $p$. For Riemannian manifolds this is the proof of the
Myers--Steenrod theorem in \cite[Theorem~5.6.15]{Pe}, and Aradi and
Kert\'esz~\cite{AK} used the same idea in Finsler geometry. In the Riemannian case
$S_q$ is smooth near $p$ and $(\dd S_q)_p=-h(\exp_p^{-1}(q),\cdot\,)$ for all $q$ close
to $p$, so that it is easy to find the $q_i$.

In the sub-Riemannian case there are two obstacles. First, if $\D_p\ne T_pM$, then every
small sphere around $p$ contains a point at which $d(p,\cdot\,)$ is not smooth
\cite[Corollary~11.6]{ABB}, so we cannot take arbitrary points $q_i$ near $p$. Second,
the initial velocities of the minimizers issuing from $p$ lie in $\D_p$ and do not span
$T_pM$; at the origin of \eqref{eq:grushin} they are all multiples of $\partial_x$.

The first obstacle is overcome by a theorem of Agrachev~\cite{Ag}. If $q$ belongs to a
certain open dense subset of a small ball around $p$, then there is only one minimizer from
$p$ to $q$. It has the form $t\mapsto\Exp_p(t\xi)$ with $\xi\in T_p^*M$, where $\Exp_p$ is
the sub-Riemannian exponential map, and $\Exp_p$ is a local diffeomorphism at $\xi$. The
second obstacle disappears when we pass from velocities to covectors. We shall see that
for these $q$
\begin{equation}\label{eq:keyintro}
  (\dd S_q)_p=-\xi ,
\end{equation}
and that $\xi$ runs through an \emph{open} subset of $T_p^*M$ as $q$ varies, no matter
how small $\D_p$ is (Lemma~\ref{lem:reverse}).

It remains to choose the $q_i$ in such a way that they are good for $p$ while their
images $gq_i$ are good for $gp$. Here it matters that Agrachev's theorem provides open
dense sets. A homeomorphism maps open dense sets to open dense sets, and two such sets
always intersect. A condition which holds only almost everywhere would not be enough,
since at this stage we do not know that $g$ preserves null sets.

In Section~\ref{sec:smooth} we recall Agrachev's theorem and prove
\eqref{eq:keyintro}. Theorem~\ref{thm:main} is proved in Section~\ref{sec:proof}. In
Section~\ref{sec:cons} we derive two consequences and work out the example of the
Grushin plane.

\section{Smooth points of the distance}\label{sec:smooth}

\subsection{The Hamiltonian flow}\label{ss:ham}
For $\lambda\in T_q^*M$ let $f_q^*\lambda\in U_q^*$ be the linear form
$u\mapsto\pair{\lambda}{f(u)}$. The sub-Riemannian Hamiltonian is
\begin{equation}\label{eq:H}
  H\colon T^*M\to\R,\qquad
  H(\lambda)=\tfrac12\abs{f_q^*\lambda}^2
            =\tfrac12\sum_{i}\pair{\lambda}{X_i(q)}^2,
\end{equation}
where $X_i=f\circ e_i$ for a local orthonormal frame $(e_i)$ of $U$. It is smooth
everywhere, also at the points where $\dim\D_q$ jumps. Let $\Phi_t$ be the flow of the
Hamiltonian vector field of $H$, and let $\pi\colon T^*M\to M$ be the projection. Since
$H(c\lambda)=c^2H(\lambda)$ for $c\in\R$, we have
$\Phi_t(c\lambda)=c\,\Phi_{ct}(\lambda)$ whenever one side is defined. For $c=-1$ this
reads
\begin{equation}\label{eq:odd}
  \Phi_t(-\lambda)=-\Phi_{-t}(\lambda).
\end{equation}
The exponential map at $p\in M$ is
\begin{equation}\label{eq:exp}
  \Exp_p\colon\cA_p\to M,\qquad \Exp_p(\xi)=\pi(\Phi_1(\xi)),
\end{equation}
where $\cA_p\subset T_p^*M$ is the open set of all $\xi$ for which $\Phi_1(\xi)$ is
defined. For $\xi\in\cA_p$ we have $\Exp_p(t\xi)=\pi(\Phi_t(\xi))$, $0\le t\le1$. This
curve is horizontal, has constant speed $\sqrt{2H(\xi)}$, and is called the
\emph{normal geodesic} with initial covector $\xi$ \cite[Theorem~4.25]{ABB}.

\subsection{Agrachev's theorem}\label{ss:agrachev}
Minimizers, that is, horizontal curves with $\ell(\gamma)=d(\gamma(0),\gamma(1))$, will
always be parametrized on $[0,1]$ with constant speed. Let $p\in M$. Following
\cite{Ag}, we say that $q\ne p$ is a \emph{smooth point with respect to $p$} if there is
$\xi\in\cA_p$ such that
\begin{equation}\label{eq:smoothpt}
\begin{gathered}
  t\mapsto\Exp_p(t\xi)\ \text{is the only minimizer from $p$ to $q=\Exp_p(\xi)$,}\\
  (\dd\Exp_p)_\xi\colon T_p^*M\to T_qM\ \text{is invertible.}
\end{gathered}
\end{equation}
In \cite[Definition~11.7]{ABB} it is required that the minimizer from $p$ to $q$ be
unique and strictly normal and that $q$ be not conjugate to $p$ along it. This is the
same condition, because the endpoints of a normal geodesic with an abnormal lift are
conjugate \cite[Remark~8.46]{ABB}. In particular, $\xi$ is uniquely determined by $q$.
We write $\xi=\xi_p(q)$ and denote by $\Sigma_p$ the set of all smooth points with
respect to $p$. For $x\in M$ and $R>0$ let
\[
  B(x,R)=\{y\in M:d(x,y)<R\},\qquad \Bbar(x,R)=\{y\in M:d(x,y)\le R\}.
\]

\begin{theorem}[Agrachev]\label{thm:agrachev}
Let $p\in M$ and $R>0$ be such that $\Bbar(p,R)$ is compact. Then
$\Sigma_p\cap B(p,R)$ is open and dense in $B(p,R)$, the function $S_p$ is
$C^\infty$ on $\Sigma_p\cap B(p,R)$, and
\begin{equation}\label{eq:terminal}
  (\dd S_p)_q=\Phi_1\bigl(\xi_p(q)\bigr)\in T_q^*M,\qquad q\in\Sigma_p\cap B(p,R).
\end{equation}
\end{theorem}

For complete manifolds and distributions of constant rank, the theorem was proved in
\cite{Ag}. For the general case we refer to \cite[Theorem~11.8]{ABB} and, for
\eqref{eq:terminal}, to \cite[Proposition~11.4]{ABB}. There the bundle $U$ is assumed to
be trivial. This is no restriction, because every sub-Riemannian structure is equivalent
to one with a trivial bundle, and equivalent structures have the same distance and the
same Hamiltonian \cite[Corollary~3.27 and Exercise~4.23]{ABB}. Note that $p$ may well be
a singular point, and that $\dim\D_p$ may be smaller than $\dim\D_x$ for $x$ near $p$.
There may also be minimizers issuing from $p$ which are not normal. By the theorem, their
endpoints in $B(p,R)$ lie in $B(p,R)\setminus\Sigma_p$, a closed subset of $B(p,R)$ without
interior points, and so they do no harm in what follows.

\subsection{Interchanging the endpoints}\label{ss:reverse}
Theorem~\ref{thm:agrachev} describes $S_p$ near $q$, whereas in \eqref{eq:idea} we need
$S_q$ near $p$. The next lemma provides the link. When $d$ is complete, it is known that
$d^2$ is smooth near $(p,q)$ as a function of two variables \cite{Ag,BR2}, and this
contains the smoothness statement in (i). We give the short argument, since we do not
assume completeness and since our proof depends on \eqref{eq:key} and on (ii).

\begin{lemma}\label{lem:reverse}
Let $p\in M$, let $r>0$ be such that $\Bbar(p,2r)$ is compact, and put
$W_p=\Sigma_p\cap B(p,r)$.
\begin{enumerate}[label=\textup{(\roman*)},leftmargin=2.2em]
\item If $q\in W_p$, then $p\in\Sigma_q$, the function $S_q$ is $C^\infty$ near $p$, and
\begin{equation}\label{eq:key}
  (\dd S_q)_p=-\xi_p(q).
\end{equation}
\item The map $b_p\colon W_p\to T_p^*M$, $b_p(q)=(\dd S_q)_p$, is a diffeomorphism onto
an open subset of $T_p^*M$. Its inverse is $\zeta\mapsto\Exp_p(-\zeta)$.
\end{enumerate}
\end{lemma}

\begin{proof}
(i) Let $\xi=\xi_p(q)$ and $\eta=\Phi_1(\xi)\in T_q^*M$. By \eqref{eq:odd},
\begin{equation}\label{eq:back}
  \Phi_t(-\eta)=-\Phi_{-t}(\Phi_1(\xi))=-\Phi_{1-t}(\xi),\qquad
  \Exp_q(-t\eta)=\Exp_p((1-t)\xi),\qquad 0\le t\le1.
\end{equation}
Thus $t\mapsto\Exp_q(-t\eta)$ is the minimizer from $p$ to $q$ run backwards. Since $d$
is symmetric, it is the only minimizer from $q$ to $p$.

We compare the differentials of $\Exp_p$ at $\xi$ and of $\Exp_q$ at $-\eta$. Let
$\sigma$ be the canonical symplectic form of $T^*M$. A covector $\alpha\in T_x^*M$
defines a vertical tangent vector $\alpha\up$ at each point of $T_x^*M$, and we choose
the sign of $\sigma$ such that
\[
  \sigma(\alpha\up,w)=\pair{\alpha}{\dd\pi(w)}
\]
for all $w$ tangent to $T^*M$ at this point. Let $\alpha\in T_p^*M$ and
$\beta\in T_q^*M$. By \eqref{eq:odd} we have $\pi(\Phi_{-1}(\zeta))=\Exp_q(-\zeta)$ for
$\zeta\in T_q^*M$ near $\eta$, and hence
$\dd\pi(\dd\Phi_{-1}(\beta\up))=-(\dd\Exp_q)_{-\eta}(\beta)$. Since $\Phi_1$ preserves
$\sigma$, it follows that
\begin{align*}
  \pair{\beta}{(\dd\Exp_p)_\xi(\alpha)}
  &=\sigma\bigl(\beta\up,\dd\Phi_1(\alpha\up)\bigr)
   =\sigma\bigl(\dd\Phi_{-1}(\beta\up),\alpha\up\bigr)\\
  &=-\pair{\alpha}{\dd\pi(\dd\Phi_{-1}(\beta\up))}
   =\pair{\alpha}{(\dd\Exp_q)_{-\eta}(\beta)} .
\end{align*}
In other words,
\begin{equation}\label{eq:transpose}
  (\dd\Exp_q)_{-\eta}=\bigl((\dd\Exp_p)_\xi\bigr)^{\top}\colon T_q^*M\to T_pM .
\end{equation}
By \eqref{eq:smoothpt} the right-hand side is invertible. Hence $p\in\Sigma_q$ and
$\xi_q(p)=-\eta$.

Now $d(p,q)<r$, and $\Bbar(q,r)\subset\Bbar(p,2r)$ is compact. We can therefore apply
Theorem~\ref{thm:agrachev} to the centre $q$ and the radius $r$. It shows that $S_q$ is
$C^\infty$ near $p$ and, together with \eqref{eq:back} for $t=1$, that
\[
  (\dd S_q)_p=\Phi_1(\xi_q(p))=\Phi_1(-\eta)=-\xi .
\]

(ii) By \eqref{eq:terminal}, $\xi_p(q)=\Phi_{-1}((\dd S_p)_q)$, and so
$b_p(q)=-\xi_p(q)$ depends smoothly on $q\in W_p$. Differentiating the identity
$\Exp_p(-b_p(q))=q$ we get
\[
  -(\dd\Exp_p)_{\xi_p(q)}\circ(\dd b_p)_q=\id_{T_qM} .
\]
Thus $b_p$ is injective, and so is its differential at each point. As
$\dim T_qM=\dim T_p^*M$, the inverse function theorem gives the assertion.
\end{proof}

Formulas \eqref{eq:terminal} and \eqref{eq:key} say that $\tfrac12d^2$ is a generating
function of $\Phi_1$ near $(p,q)$. For us part (ii) is the important one. The minimizer
$\gamma$ from $p$ to $q$ has the initial velocity
\[
  \dot\gamma(0)=\sum_i\pair{\xi_p(q)}{X_i(p)}\,X_i(p)\in\D_p ,
\]
which only depends on the restriction of $\xi_p(q)$ to $\D_p$. The covector $\xi_p(q)$
itself is subject to no such constraint: it fills an open subset of $T_p^*M$.

\section{Proof of Theorem~\ref{thm:main}}\label{sec:proof}

\subsection{Distance coordinates}\label{ss:coord}
For $Q=(q_1,\dots,q_n)\in M^n$, where $n=\dim M$, let
\begin{equation}\label{eq:Psi}
  \Psi_Q\colon M\to\R^n,\qquad \Psi_Q(x)=\bigl(S_{q_1}(x),\dots,S_{q_n}(x)\bigr).
\end{equation}

\begin{lemma}\label{lem:coord}
Let $p\in M$, let $r>0$ be such that $\Bbar(p,2r)$ is compact, and put
$O=B(p,r)\setminus\{p\}$. Then
\begin{equation}\label{eq:Cp}
  \cC_p=\bigl\{Q\in(\Sigma_p\cap O)^n:\
  (\dd S_{q_1})_p\wedge\dots\wedge(\dd S_{q_n})_p\ne0\bigr\}
\end{equation}
is open and dense in $O^n$. For every $Q\in\cC_p$ the map $\Psi_Q$ is a $C^\infty$
coordinate system near $p$.
\end{lemma}

\begin{proof}
By Theorem~\ref{thm:agrachev}, $W_p=\Sigma_p\cap O$ is open and dense in $O$, so
$W_p^n$ is open and dense in $O^n$. By Lemma~\ref{lem:reverse}(ii), the map
\[
  \beta\colon W_p^n\to(T_p^*M)^n,\qquad \beta(Q)=\bigl(b_p(q_1),\dots,b_p(q_n)\bigr),
\]
is a homeomorphism onto an open subset. The $n$-tuples
$(\zeta_1,\dots,\zeta_n)\in(T_p^*M)^n$ with $\zeta_1\wedge\dots\wedge\zeta_n\neq0$ form
the complement of the zero set of a nonzero polynomial, hence an open dense set. Its
preimage under $\beta$ is $\cC_p$, which is therefore open and dense in $W_p^n$, and
also in $O^n$. If $Q\in\cC_p$, then $\Psi_Q$ is $C^\infty$ near $p$ by
Lemma~\ref{lem:reverse}(i), and the components of $(\dd\Psi_Q)_p$ are linearly
independent. The last assertion follows from the inverse function theorem.
\end{proof}

\subsection{Smoothness of isometries}\label{ss:smooth}

\begin{proposition}\label{prop:smooth}
Every isometry $g$ of $(M,d)$ is a $C^\infty$ diffeomorphism.
\end{proposition}

\begin{proof}
Since $d$ induces the topology of $M$, the map $g$ is a homeomorphism. It suffices to
show that $g$ is a local diffeomorphism at each $p\in M$. Choose $r>0$ such that
$\Bbar(p,2r)$ is compact. Then $\Bbar(gp,2r)=g(\Bbar(p,2r))$ is compact as well. Let
\[
  O=B(p,r)\setminus\{p\},\qquad O'=B(gp,r)\setminus\{gp\}=g(O),
\]
and let $\cC_p\subset O^n$ and $\cC_{gp}\subset(O')^n$ be the open dense sets of
Lemma~\ref{lem:coord}. The map $Q\mapsto gQ=(gq_1,\dots,gq_n)$ is a homeomorphism of
$O^n$ onto $(O')^n$. Hence $\{Q\in O^n:gQ\in\cC_{gp}\}$ is open and dense in $O^n$, and
we can choose
\begin{equation}\label{eq:choice}
  Q\in\cC_p\qquad\text{with}\qquad gQ\in\cC_{gp}.
\end{equation}
For $x\in M$ and $1\le i\le n$,
\[
  S_{gq_i}(gx)=\tfrac12d(gq_i,gx)^2=\tfrac12d(q_i,x)^2=S_{q_i}(x),
  \qquad\text{that is,}\qquad \Psi_{gQ}\circ g=\Psi_Q .
\]
By Lemma~\ref{lem:coord}, there is an open neighbourhood $V'$ of $gp$ on which
$\Psi_{gQ}$ is a diffeomorphism onto an open subset of $\R^n$, and an open neighbourhood
$V\subset g^{-1}(V')$ of $p$ on which $\Psi_Q$ is a diffeomorphism onto an open subset
of $\R^n$. On $V$ we have
\begin{equation}\label{eq:formula}
  g=(\Psi_{gQ}|_{V'})^{-1}\circ\Psi_Q ,
\end{equation}
so $g$ is a local diffeomorphism at $p$.
\end{proof}

\begin{remark}\label{rem:local}
(a) The proof is local, and source and target need not be the same. Let $\Omega$ and
$\Omega'$ be open subsets of connected sub-Riemannian manifolds $(M,d)$ and $(M',d')$,
and let $g\colon\Omega\to\Omega'$ be a bijection with $d'(gx,gy)=d(x,y)$ for all
$x,y\in\Omega$. Then $g$ is a $C^\infty$ diffeomorphism. Indeed, $\dim M=\dim M'$ by
invariance of domain, and we may repeat the argument above with $r$ so small that
$B(p,r)\subset\Omega$, $B(gp,r)\subset\Omega'$ and the closed balls of radius $2r$ are
compact.

(b) The normal geodesic with initial covector $\xi$ has length $\sqrt{2H(\xi)}$, and
hence $S_q=H\circ\xi_q$ on $\Sigma_q$. If $p\in\Sigma_q$ is as in
Lemma~\ref{lem:reverse}, then $\xi_q$ is smooth near $p$ by \eqref{eq:terminal}, and
since $\Exp_q\circ\,\xi_q=\id$, it is a local inverse of $\Exp_q$ there. Now suppose
that $M$, $U$, $f$ and the metric of $U$ are real analytic. Then $H$ and $\Exp_q$ are
real analytic, so the maps in \eqref{eq:formula} are real analytic as well. Thus all
isometries are real analytic in this case.
\end{remark}

\subsection{The Lie group structure}\label{ss:lie}
We collect the facts from the theory of transformation groups that we need. Let
$(X,\rho)$ be a connected, locally compact metric space.
\begin{enumerate}[label=\textup{(\alph*)},leftmargin=2.2em]
\item On $\Isom(X,\rho)$ the compact-open topology coincides with the topology of
pointwise convergence, and $\Isom(X,\rho)$ is a topological group
\cite[Lemmas~5.B.1--5.B.3]{CdH}. It acts continuously on $X$, because
$\rho(g'x',gx)\le\rho(x',x)+\rho(g'x,gx)$.
\item $\Isom(X,\rho)$ is locally compact, and the map $(g,x)\mapsto(gx,x)$ from
$\Isom(X,\rho)\times X$ to $X\times X$ is proper. In particular, all isotropy
subgroups are compact. This is the theorem of van~Dantzig and van~der
Waerden~\cite{DW}; see \cite[Theorem~I.4.7]{KN} and \cite{MaS}.
\item If $X$ is second countable, then so is $\Isom(X,\rho)$
\cite[Theorem~XII.5.2]{Du}.
\item Let $G$ be a locally compact group which acts continuously and effectively on a
connected smooth manifold by $C^\infty$ diffeomorphisms. Then $G$ is a Lie group, and
the action is $C^\infty$. This is the theorem of Bochner and
Montgomery~\cite{BM1,BM2}; see \cite[pp.~208 and~212]{MZ} and
\cite[Theorem~2.3]{LMZ}.
\end{enumerate}

\begin{proof}[Proof of Theorem~\ref{thm:main}]
The first statement is Proposition~\ref{prop:smooth}. Since $(M,d)$ is a connected,
locally compact and second countable metric space, (a), (b) and (c) show that
$G=\Isom(M,d)$ is a locally compact, second countable topological group which acts
continuously on $M$ and has compact isotropy subgroups. The action is effective by
definition, and by Proposition~\ref{prop:smooth} each $g\in G$ is a $C^\infty$
diffeomorphism. The remaining statements now follow from (d).
\end{proof}

\section{Two consequences and an example}\label{sec:cons}

\subsection{Isometries preserve the structure}\label{ss:structure}
For a diffeomorphism $g$ of $M$ let
\[
  \hat g\colon T^*M\to T^*M,\qquad
  \hat g(\lambda)=\lambda\circ(\dd g_q)^{-1}\in T_{gq}^*M\quad(\lambda\in T_q^*M).
\]
The next result corresponds to the relation $g^*h=h$ in the Myers--Steenrod theorem.

\begin{proposition}\label{prop:structure}
A bijection $g\colon M\to M$ is an isometry of $(M,d)$ if and only if it is a
$C^\infty$ diffeomorphism with
\begin{equation}\label{eq:structure}
  \dd g_q(\D_q)=\D_{gq},\qquad \norm{\dd g_q(v)}=\norm v
  \qquad\text{for all }q\in M,\ v\in\D_q .
\end{equation}
In this case $H\circ\hat g=H$, and
\begin{equation}\label{eq:equivariant}
  g(\Exp_p(\xi))=\Exp_{gp}(\hat g(\xi)),\qquad p\in M,\ \xi\in\cA_p .
\end{equation}
\end{proposition}

\begin{proof}
A diffeomorphism with \eqref{eq:structure} maps horizontal curves to horizontal curves
of the same length, and so does its inverse. (The control of minimal norm of a curve is
measurable, see \cite[Lemma~3.12]{ABB}.) Hence it is an isometry.

Conversely, let $g$ be an isometry. It is a $C^\infty$ diffeomorphism by
Proposition~\ref{prop:smooth}. We first recover $H$ from $d$. For
$\varphi\in C^\infty(M)$ and $q\in M$ we claim that
\begin{equation}\label{eq:slope}
  \limsup_{x\to q}\frac{\abs{\varphi(x)-\varphi(q)}}{d(x,q)}
  =\sqrt{2H((\dd\varphi)_q)} .
\end{equation}
By \eqref{eq:norm} and \eqref{eq:H}, $\abs{\pair{\lambda}{v}}\le\sqrt{2H(\lambda)}\,\norm v$
for $\lambda\in T_x^*M$ and $v\in\D_x$. We integrate this inequality with
$\lambda=\dd\varphi$ along horizontal curves from $q$ to $x$ whose lengths tend to
$d(q,x)$ and obtain
\[
  \abs{\varphi(x)-\varphi(q)}\le d(q,x)\,
  \sup\bigl\{\sqrt{2H((\dd\varphi)_y)}:d(q,y)\le2\,d(q,x)\bigr\}.
\]
Since $H$ is continuous, this gives ``$\le$'' in \eqref{eq:slope}. To prove
``$\ge$'' we may assume that $H((\dd\varphi)_q)>0$. By \eqref{eq:H} there is a unit vector
$u\in U_q$ with $\pair{(\dd\varphi)_q}{f(u)}=\sqrt{2H((\dd\varphi)_q)}$. Extend $u$ to a local
section $\sigma$ of $U$ with $\abs\sigma=1$, and let $\gamma$ be the integral curve of
$f\circ\sigma$ with $\gamma(0)=q$. Then
\[
  d(q,\gamma(t))\le t\qquad\text{and}\qquad
  \varphi(\gamma(t))-\varphi(q)=t\sqrt{2H((\dd\varphi)_q)}+o(t)\qquad(t\downarrow0),
\]
and \eqref{eq:slope} follows.

The left-hand side of \eqref{eq:slope} is defined in terms of $d$ alone. Applying the
formula to $\varphi$ at $gq$ and to $\varphi\circ g$ at $q$, we therefore find
$H((\dd\varphi)_{gq}\circ\dd g_q)=H((\dd\varphi)_{gq})$. Here $(\dd\varphi)_{gq}$ can be any
element of $T_{gq}^*M$, and thus $H\circ\hat g=H$. By \eqref{eq:norm} and \eqref{eq:H},
\[
  \sqrt{2H(\lambda)}=\max\{\pair{\lambda}{v}:v\in\D_q,\ \norm v\le1\},\qquad
  \lambda\in T_q^*M,
\]
is the support function of the unit ball of $\D_q$. This ball is compact and convex, so
it is determined by its support function. Consequently $\dd g_q$ maps the unit ball of
$\D_q$ onto the unit ball of $\D_{gq}$, which is \eqref{eq:structure}. Finally,
$\hat g$ is a symplectic diffeomorphism with $H\circ\hat g=H$. Hence it commutes with
$\Phi_t$, and \eqref{eq:equivariant} follows from $\pi\circ\hat g=g\circ\pi$.
\end{proof}

\begin{remark}\label{rem:Uiso}
If $f$ is injective and $g$ is an isometry, then $g_U=f^{-1}\circ\dd g\circ f$ is
well defined and smooth by \eqref{eq:structure}, and it satisfies \eqref{eq:Uiso} because
$\norm{f(u)}=\abs u$. Thus $\Isom(M,d)=I(M)$ in this case.
\end{remark}

\subsection{Invariant Riemannian metrics}\label{ss:riem}
Capogna and Le~Donne proved that on an equiregular manifold every \emph{compact}
subgroup of $\Isom(M,d)$ preserves a Riemannian metric which extends the
sub-Riemannian one \cite[Theorem~1.6(ii)]{CL}. With Theorem~\ref{thm:main} at our
disposal, we can treat the whole group.

\begin{corollary}\label{cor:riem}
There is a Riemannian metric $h$ on $M$ with $\Isom(M,d)\subset\Isom(M,h)$. In
particular,
\[
  \dim\Isom(M,d)\le\tfrac12n(n+1),\qquad n=\dim M .
\]
If $\dim\D_q$ does not depend on $q$, then $h$ can be chosen such that
$h(v,v)=\norm v^2$ for all $v\in\D_q$, $q\in M$.
\end{corollary}

\begin{proof}
By Theorem~\ref{thm:main} and (b) in Section~\ref{ss:lie}, $G=\Isom(M,d)$ is a Lie
group acting smoothly and properly on $M$. By a theorem of Palais
\cite[Theorem~4.3.1]{Pa2} there is a $G$-invariant Riemannian metric $h_0$ on $M$. The
bound on the dimension is \cite[Theorem~II.3.1]{Ko}. If $\D$ has constant rank, it is
a subbundle of $TM$, and it is $G$-invariant by \eqref{eq:structure}. Let $\D^\perp$ be its
orthogonal complement with respect to $h_0$. We define $h$ by $h=\norm{\cdot}^2$ on
$\D$, $h=h_0$ on $\D^\perp$, and $h(\D,\D^\perp)=0$. This metric is smooth, and it is
$G$-invariant, again by \eqref{eq:structure}.
\end{proof}

\subsection{The Grushin plane}\label{ss:grushin}
We illustrate Lemma~\ref{lem:reverse} at a singular point and compute the isometry
group of \eqref{eq:grushin}. The geodesics of this space are well known, see
\cite[Chapter~9]{ABB}, and we only recall what we need.

\begin{example}\label{ex:grushin}
Let $M=\R^2$ with the structure \eqref{eq:grushin}. We write $(a,b)$ for the covector
$a\,\dd x+b\,\dd y$, so that $H=\tfrac12(a^2+x^2b^2)$. Solving Hamilton's equations with
initial point $0$, we find $\Exp_0(t(a,0))=(at,0)$ and
\begin{equation}\label{eq:gexp}
  \Exp_0(t(a,b))=\Bigl(\frac{a\sin bt}{b},\ \frac{a^2(2bt-\sin2bt)}{4b^2}\Bigr),
  \qquad b\ne0 .
\end{equation}
All these geodesics start in the direction $\pm\partial_x$. An abnormal lift
$(a(t),b(t))\ne0$ of a horizontal curve would satisfy $a=0$ and $xb=0$, so the curve would
lie in $\{x=0\}$ and hence be constant. Therefore all nonconstant minimizers are normal,
and in particular smooth. The geodesics with initial covectors $(a,b)$ and $(-a,b)$ are
exchanged by the isometry $(x,y)\mapsto(-x,y)$ and meet at $t=\pi/\abs b$ on the line
$\{x=0\}$. Neither of them can be minimizing beyond this time, for otherwise there would
be a minimizer with a corner. For $0<\abs b<\pi$ and $(x,y)=\Exp_0(a,b)$ we have
\begin{gather*}
  \frac y{x^2}=\theta(b),\qquad \theta(b)=\frac{2b-\sin2b}{4\sin^2b},\qquad
  \theta'(b)=\frac{\sin b-b\cos b}{\sin^3b}>0,\\
  \det(\dd\Exp_0)_{(a,b)}=\frac{a^2(\sin b-b\cos b)}{b^3}>0 ,
\end{gather*}
and $\theta(b)\to\pm\infty$ as $b\to\pm\pi$. Since $d$ is complete, every point is joined to
$0$ by a minimizer. A point $(0,y)$ with $y\ne0$ is reached by two of them, with
$\abs b=\pi$. It follows that $\Sigma_0=\{x\ne0\}$, that $\Exp_0$ is a diffeomorphism from
\begin{equation}\label{eq:strip}
  \{(a,b)\in T_0^*\R^2:a\ne0,\ \abs b<\pi\}
\end{equation}
onto $\Sigma_0$, and by \eqref{eq:key} that the covectors $(\dd S_q)_0$, $q\in\Sigma_0$,
fill the open set \eqref{eq:strip}. If $q_i=\Exp_0(a_i,b_i)$, $i=1,2$, with $(a_i,b_i)$ in
\eqref{eq:strip}, then
\[
  (\dd S_{q_1}\wedge\dd S_{q_2})_0=(a_1b_2-a_2b_1)\,\dd x\wedge\dd y .
\]
Thus $S_{q_1}$ and $S_{q_2}$ are coordinates near the singular point $0$ if and only if
$a_1b_2\neq a_2b_1$.

Now let $g$ be an isometry. By \eqref{eq:structure}, $g$ preserves the line $\{x=0\}$,
on which $\dim\D_q=1$. Since the translations in the $y$-direction are isometries, we may
assume that $g(0)=0$. Then $g(\Sigma_0)=\Sigma_0$, and by Proposition~\ref{prop:structure}
the linear map $\hat g$ on $T_0^*\R^2$ preserves $H|_{T_0^*\R^2}=\tfrac12a^2$ and the set
\eqref{eq:strip}. The only linear maps with these two properties are
$(a,b)\mapsto(\pm a,\pm b)$. As $\Sigma_0$ is dense, \eqref{eq:equivariant} yields
\begin{equation}\label{eq:gisom}
  \Isom(\R^2,d)=\bigl\{(x,y)\mapsto(\varepsilon_1x,\varepsilon_2y+c):
  \varepsilon_1,\varepsilon_2\in\{1,-1\},\ c\in\R\bigr\}.
\end{equation}
This is a one-dimensional Lie group. The isometry $s(x,y)=(x,-y)$ fixes $0$ and
satisfies $\dd s_0=\id$ on $\D_0=\R\,\partial_x$, although $s\ne\id$. On a connected
equiregular manifold this cannot happen, because there an isometry is determined by its
value and its horizontal differential at one point \cite[Corollary~1.8]{CL}.
\end{example}

\section*{Declarations}

\subsection*{Acknowledgements}
Zaili Yan is supported by the Zhejiang Provincial Natural Science Foundation of China
(Grant No.~LMS25A010010). Hui Zhang is supported by the National Natural Science
Foundation of China (Grant No.~12301032), the Natural Science Foundation of Jiangsu
Province (Grant No.~BK20230803) and the Zhishan Scholars Programs of Southeast
University (Grant No.~2242024RCB0039). Shaoxiang Zhang is partially supported by the
Natural Science Foundation of Shandong Province (Grant No.~ZR2026MS0024) and the Science
and Technology Support Plan for Youth Innovation of Colleges and Universities of
Shandong Province of China (Grant No.~2023KJ090).

\subsection*{AI disclosure}
The authors used ChatGPT to assist in developing and checking
arguments and examples, organizing the manuscript and editing
the English text. The authors verified the mathematical statements,
proofs, computations, references and conclusions and take full
responsibility for the content of this manuscript.

\subsection*{Data availability}
This manuscript has no associated data.

\subsection*{Conflicts of interest}
The authors declare that they have no conflict of interest.

\end{document}